\documentclass[11pt]{amsart}
\usepackage{amssymb,amsmath,enumitem}
\usepackage[margin=1.15in]{geometry}
\usepackage[colorlinks=true,linkcolor=blue,citecolor=blue]{hyperref}

\newtheorem{thm}{Theorem}[section]
\newtheorem{prop}[thm]{Proposition}
\newtheorem{lem}[thm]{Lemma}
\newtheorem{cor}[thm]{Corollary}
\newtheorem{conj}[thm]{Conjecture}
\theoremstyle{definition}
\newtheorem{defn}[thm]{Definition}
\newtheorem{rem}[thm]{Remark}
\newtheorem{abs}[thm]{}

\newcommand{\F}{\mathbb{F}}
\newcommand{\Z}{\mathbb{Z}}
\newcommand{\Q}{\mathbb{Q}}
\newcommand{\Qlb}{\overline{\mathbb{Q}}_\ell}
\newcommand{\Zb}{\overline{\mathbb{Z}}}
\newcommand{\G}{\mathbf{G}}
\newcommand{\Lb}{\mathbf{L}}
\newcommand{\Pb}{\mathbf{P}}
\newcommand{\cE}{\mathcal{E}}
\newcommand{\cH}{\mathcal{H}}
\newcommand{\T}{\mathbf{T}}
\newcommand{\gl}{\mathfrak{G}}
\newcommand{\Irr}{\operatorname{Irr}}
\newcommand{\Res}{\operatorname{Res}}
\newcommand{\Sp}{\mathrm{Sp}}
\newcommand{\SL}{\mathrm{SL}}
\newcommand{\GL}{\mathrm{GL}}
\newcommand{\ch}{\chi}
\newcommand{\leg}[2]{\left(\frac{#1}{#2}\right)}
\newcommand{\BC}{\mathrm{BC}}

\title{Character sheaves and Glauberman correspondence}
\author[Meinolf Geck]{Meinolf Geck}
\address{IDSR - Lehrstuhl f\"ur Algebra, Universit\"at Stuttgart,
Pfaffenwaldring 57, D--70569 Stuttgart, Germany}
\email{meinolf.geck@mathematik.uni-stuttgart.de}
\dedicatory{Dedicated to the memory of Paul Fong and Bhama Srinivasan}
\subjclass{Primary 20C33; Secondary 20C15, 20G40}
\keywords{Glauberman correspondence, finite groups of Lie type, character
sheaves}

\date{7 December 2026}

\begin{document}

\begin{abstract}
This paper is concerned with the Glauberman correspondence for the characters
of groups of Lie type over a finite field with $q$ elements; its content
was developed in extended collaboration with Claude (Anthropic). A certain
congruence condition for Green functions, first formulated by
\mbox{Hartley--Turull} (1994) and then proved in general by Geck (2020),
played an important role in this context. We propose a more general,
geometric version of that congruence condition in terms of character
sheaves, and we provide some evidence for it. Our hope is that this will
help to remove some remaining conditions on $q$ in Lusztig's theory of
character sheaves. In an appendix, we prove an integrality property of character sheaves that
comes up in our work; it was first stated by Lusztig (1985) and may be of
independent interest.
\end{abstract}

\maketitle

\section{Introduction}\label{sec:intro}

Let $\Gamma$ be a finite group and $S$ a solvable group of automorphisms of $\Gamma$ such that $|S|$ and $|\Gamma|$ are coprime. Glauberman \cite{Gl68} showed that there is a natural bijection $\theta\mapsto\theta^*$ between the $S$-invariant irreducible characters of $\Gamma$ and the irreducible characters of the fixed-point subgroup $C_\Gamma(S)$. This correspondence has found numerous applications in the character theory of finite groups; see, e.g., \cite{Na18}.
In general, however, it is not easy to describe explicitly. Hartley and Turull \cite{HT94} showed that the degree $\theta^*(1)$ divides $\theta(1)$, provided that a certain congruence condition for finite groups of Lie type holds.

Using the classification of finite simple groups, Hartley and Turull reduced the proof of this divisibility to the case where $\Gamma=G(\F_{q^r})$ is a finite group of Lie type, $S$ is generated by a field automorphism of prime order $r$, and $C_\Gamma(S)=G(\F_q)$. In this case they needed a congruence condition modulo $r$ for the Green functions of $G(\F_q)$ and $G(\F_{q^r})$, that is, for the values of Deligne--Lusztig characters on unipotent elements. They verified this condition in a number of cases, for example for groups of type $A$. In general, the condition was proved in \cite{Ge20}, using Lusztig's theory of character sheaves; this completes the proof that $\theta^*(1)$ divides $\theta(1)$.

In this paper we propose a more general version of that congruence condition, formulated in terms of character sheaves. Roughly speaking, a character sheaf $A$ on the algebraic group $G$ which is defined over $\F_q$ gives rise to class functions $\ch^{(q)}_A$ on $G(\F_q)$ and $\ch^{(q^r)}_A$ on $G(\F_{q^r})$; the various functions $\ch^{(q)}_A$ form an orthonormal basis of the space of class functions on $G(\F_q)$. Our Conjecture~\ref{conj:BC} states that, for suitable primes $r$, the Glauberman correspondence (extended linearly, and taking into account certain signs) maps $\ch^{(q^r)}_A$ to $\ch^{(q)}_A$. For the Deligne--Lusztig characters, which are characteristic functions of complexes induced from tori, this can be deduced from a recent result of Cotner \cite{Co26}, and it then implies the congruence of Hartley and Turull (at least for sufficiently large primes~$r$; see Proposition~\ref{prop:HT}). The interesting new cases are the cuspidal character sheaves.

Our main motivation is the following. Lusztig \cite{L90} showed that the characteristic functions of the complexes obtained by inducing cuspidal character sheaves from Levi subgroups are given by Lusztig induction. This fact is a crucial ingredient in Lusztig's program for computing the character table of $G(\F_q)$ outlined in \cite[0.4]{L92b}. However, Lusztig's result requires $q$ to be sufficiently large. Shoji \cite{Sh95,Sh96} removed this condition when the centre of $G$ is connected, but it remains in general, for example for $\Sp_{2n}$ or $\SL_n$. In
Theorem~\ref{thm:reduction} we show that our conjecture is closely related to
this question, and we hope that this might help to remove the remaining
conditions on $q$ in Lusztig's result. In fact, our ultimate hope is that, for this purpose, it
will be sufficient to establish the conjecture for cuspidal character sheaves
only.

We also provide some evidence for the conjecture. First, it holds when $p$ and $q$ are sufficiently large, at least for groups with a simply connected derived subgroup and under a somewhat stronger congruence condition on $r$ (Theorem~\ref{thm:general}). Second, we verify it for the cuspidal character sheaves of $\SL_2(\F_q)$ and $\Sp_4(\F_q)$, $q$ odd, using the known character tables, and for the cuspidal unipotent character sheaves of a group of type $E_7$, $p\neq2$, using results of \cite{Ge25} (Section~\ref{sec:tables}). We hope to be able to treat
further cases in a sequel \cite{partII}. In an appendix, we prove that, for Lusztig's normalization, the Frobenius eigenvalues on the stalks of character sheaves, and hence the values of their characteristic functions, are algebraic integers (Theorem~\ref{thm:integral}); the integrality of the values was stated by Lusztig \cite[V, 25.6]{L85} without a detailed proof.

This paper is dedicated to the memory of Paul Fong and Bhama Srinivasan. Srinivasan's character table of $\Sp_4(\F_q)$ \cite{Sr68}, and the work of Fong and Srinivasan on the blocks of finite classical groups \cite{FS89}, are classical references in the representation theory of finite groups of Lie type. Chapter~V of Srinivasan's book \cite{Sr79} gives an introduction to the basic properties of $\ell$-adic cohomology with compact support, some of which are also used in the Appendix.

\subsection*{Acknowledgements} The conjecture, the reduction theorem, and the arguments in Sections~\ref{sec:conj}--\ref{sec:tables} and in the Appendix were developed in extended collaboration with Claude (Anthropic), an AI system, which also drafted much of the text. The author checked all arguments and takes full responsibility for the content. The author thanks George Lusztig for helpful comments on the Appendix. This work is a contribution to the SFB-TRR 195 ``Symbolic Tools in
Mathematics and their Application'' of the German Research Foundation
(DFG); Project-ID 286237555.

\section{Glauberman descent and the conjecture}\label{sec:conj}

We use standard notation from the character theory of finite groups \cite{Is76}. Characters and class functions of a finite group $\Gamma$ take values in $\mathbb C$. We write $\Irr(\Gamma)$ for the set of irreducible characters, and
\[\langle f,f'\rangle_\Gamma=|\Gamma|^{-1}\sum_{g\in\Gamma}f(g)\overline{f'(g)},\qquad \|f\|=\langle f,f\rangle_\Gamma^{1/2}\]
for class functions $f,f'$ on $\Gamma$. Let $\mu_m\subseteq\mathbb C$ be the group of $m$-th roots of unity, $\Q^{\mathrm{ab}}=\bigcup_m\Q(\mu_m)$ the field generated by all roots of unity, and $\Zb$ the ring of algebraic integers in $\mathbb C$. All character values of finite groups lie in $\Q^{\mathrm{ab}}\cap\Zb$. On $\Q^{\mathrm{ab}}$, complex conjugation is the automorphism that inverts all roots of unity. Since $\mathrm{Gal}(\Q^{\mathrm{ab}}/\Q)$ is abelian, every automorphism $\tau$ of $\Q^{\mathrm{ab}}$ commutes with complex conjugation. Hence $\|\tau\circ f\|^2=\tau(\|f\|^2)$ for every class function $f$ with values in $\Q^{\mathrm{ab}}$; in particular, $\|\tau\circ f\|=\|f\|$ whenever $\|f\|^2\in\Q$. The prime $r$ will always be a rational prime, and $\mathfrak r$ denotes a prime ideal of $\Zb$ containing $r$.

\begin{abs} {\bf Glauberman descent.}\label{ss:descent}
Let $r$ be a prime, $\Gamma$ a finite group of order prime to $r$, and $\sigma$ an automorphism of $\Gamma$ of order $r$, with fixed points $\Gamma^\sigma$. Every $\sigma$-stable $\rho\in\Irr(\Gamma)$ has a unique extension $\tilde\rho$ to $\Gamma\rtimes\langle\sigma\rangle$ whose determinant has order prime to $r$, its \emph{canonical extension}. By Glauberman's theorem \cite{Gl68} (see also \cite[13.6]{Is76} and \cite[\S 2.3]{Na18}), there are a bijection $\rho\mapsto\rho^*$ from the $\sigma$-stable irreducible characters of $\Gamma$ onto $\Irr(\Gamma^\sigma)$ and signs $\varepsilon_\rho=\pm1$ such that
\[\tilde\rho(g\sigma)=\varepsilon_\rho\,\rho^*(g)\qquad\text{for all }g\in\Gamma^\sigma.\]
Now let $\operatorname{CF}_\sigma(\Gamma)$ be the space of $\sigma$-invariant class
functions on $\Gamma$. We have an orthogonal direct sum decomposition
$\operatorname{CF}_\sigma(\Gamma)=V\oplus V'$, where $V$ is the span of the $\sigma$-stable
irreducible characters of $\Gamma$, and $V'$ is the span of the orbit sums
$\rho+\rho\circ\sigma+\dots+\rho\circ\sigma^{r-1}$ of the irreducible
characters that are not $\sigma$-stable. We define the \emph{Glauberman
descent} to be the linear map $\gl$ from $\operatorname{CF}_\sigma(\Gamma)$ to the
space of all class functions on $\Gamma^\sigma$ such that $\gl(\rho)=
\varepsilon_\rho\rho^*$ for all $\sigma$-stable $\rho\in\Irr(\Gamma)$,
and $\gl(\gamma)=0$ for all $\gamma\in V'$.
\end{abs}

Thus, $\gl$ is the Glauberman correspondence, extended linearly, with the
signs left in. The map $\gl$ vanishes on $V'$ and maps $V$ isometrically
onto the space of class functions on $\Gamma^\sigma$; its inverse on $V$
is the base change map $\BC$ of Cotner \cite[\S2]{Co26}. Thus $\gl=\BC^{-1}
\circ\pi_V$, where $\pi_V\colon \operatorname{CF}_\sigma(\Gamma)\rightarrow V$ is
the orthogonal projection onto $V$, and in particular
\begin{equation}\label{eq:norm}
\|\gl(\gamma)\|\le\|\gamma\|\qquad\text{for every $\gamma\in \operatorname{CF}_\sigma
(\Gamma)$}.
\end{equation}
Moreover, $\gl$ commutes with the action of Galois automorphisms on
character values, since these map canonical extensions to canonical extensions.

\begin{lem}\label{lem:restriction}
Let $\rho\in\Irr(\Gamma)$ be $\sigma$-stable. Then $\Res^\Gamma_{\Gamma^\sigma}(\rho)=\varepsilon_\rho\rho^*+r\beta_\rho$ for a character $\beta_\rho$ of $\Gamma^\sigma$ (possibly zero). Consequently, we have
\[ \Res^\Gamma_{\Gamma^\sigma}(\gamma)-\gl(\gamma)\in r\cdot
\Z\Irr(\Gamma^\sigma) \qquad\mbox{for every virtual character
$\gamma\in \operatorname{CF}_\sigma(\Gamma)$}.\]
\end{lem}

\begin{proof} For the first statement, see, e.g., \cite[Theorem~2.9]{Na18}.
For the second statement, note that the restriction of an orbit sum of
length~$r$ is~$r$ times the restriction of one of its members.
\end{proof}

Evaluating at $1$, Lemma~\ref{lem:restriction} gives Glauberman's congruence $\rho(1)\equiv\varepsilon_\rho\rho^*(1)\pmod r$. It also gives a practical way to identify Glauberman correspondents.

\begin{lem}\label{lem:detect}
Let $r>2$, let $\rho\in\Irr(\Gamma)$ be $\sigma$-stable, and let $\mathfrak r$ be a prime ideal of $\Zb$ containing $r$. Suppose that $\chi\in\Irr(\Gamma^\sigma)$ and $\varepsilon\in\{\pm1\}$ satisfy $\rho(g)\equiv\varepsilon\chi(g)\pmod{\mathfrak r}$ for all $g\in\Gamma^\sigma$. Then $\rho^*=\chi$ and $\varepsilon_\rho=\varepsilon$.
\end{lem}

\begin{proof}
By Lemma~\ref{lem:restriction}, $\varepsilon_\rho\rho^*(g)\equiv\varepsilon\chi(g)\pmod{\mathfrak r}$ for all $g\in\Gamma^\sigma$. Consider the integer
\[ \langle\varepsilon\chi-\varepsilon_\rho\rho^*,\chi\rangle=|\Gamma^\sigma|^{-1}\sum_{g\in \Gamma^\sigma}(\varepsilon\chi-\varepsilon_\rho\rho^*)(g)\overline{\chi(g)}.\]
Then $|\Gamma^\sigma|$ times this integer lies in $\mathfrak r\cap\Z=r\Z$; since $r\nmid|\Gamma^\sigma|$, the integer itself lies in $r\Z$. If $\rho^*\neq\chi$, this integer is $\varepsilon=\pm1$, which is impossible. So $\rho^*=\chi$, and then the integer is $\varepsilon-\varepsilon_\rho\in\{0,\pm2\}$. Since $r>2$, it is $0$.
\end{proof}

\begin{abs} {\bf Characteristic functions of character sheaves.}\label{ss:charfun}
Let $\G$ be a connected reductive group over $\F_q$ where $q=p^f$ for some
$f\geq 1$. Let $F\colon \G\rightarrow \G$ be the corresponding Frobenius map
and put
\[ G=\G^F=\{g \in \G\mid F(g)=g\}.\]
(Thus Suzuki and Ree groups are excluded.) For general background, see
\cite{MaTe}. Let $e$ be the exponent of $G$, and let $r$ be a prime not
dividing $|G|$. Then we also have $r\nmid|\G^{F^r}|$; see
\cite[Lemma~2.1]{Co26}. We write $\gl_r$ for the Glauberman descent from
$\G^{F^r}$ to $G=(\G^{F^r})^F$, with $\sigma=F$, and $\BC_r$ for the
corresponding base change map (\S\ref{ss:descent}).
\end{abs}

We recall some results from Lusztig's theory of character sheaves
\cite{L85}; see \cite[\S 2.7]{GeMa} for a first introduction.
Character sheaves are complexes of $\Qlb$-sheaves, where $\ell\neq p$ is a prime, so their characteristic functions take values in $\Qlb$. To compare them with characters, we fix a field isomorphism $\Qlb\cong\mathbb C$. It maps algebraic integers to algebraic integers, and roots of unity to roots of unity. Below we shall see that, for a suitable normalization, the characteristic functions take values in $\Q^{\mathrm{ab}}\cap\Zb$. On these values the induced complex conjugation inverts roots of unity, so it does not depend on the choice of the isomorphism. Let $A$ be an $F$-stable character sheaf on $\G$; thus $A$ is a simple perverse sheaf on $\G$ with $F^*A\cong A$. Fix an isomorphism $\varphi\colon F^*A\to A$. Let $\mathcal H^iA$ be the $i$-th cohomology sheaf of $A$, and $\mathcal H^i_gA$ its stalk at $g\in\G$. If $g\in G$, the stalk of $F^*\mathcal H^iA$ at $g$ is $\mathcal H^i_{F(g)}A=\mathcal H^i_gA$, so $\varphi$ induces a linear map $\varphi_{i,g}$ of $\mathcal H^i_gA$. The \emph{characteristic function} of $(A,\varphi)$ is the class function
\[\ch_{A,\varphi}(g)=\sum_i(-1)^i\operatorname{Tr}\bigl(\varphi_{i,g},\mathcal H^i_gA\bigr)\qquad(g\in G),\]
see \cite[II, 8.4]{L85}. The isomorphism $\varphi$ also induces an isomorphism
\[\varphi^{(r)}=\varphi\circ F^*\varphi\circ\dots\circ(F^{r-1})^*\varphi\colon(F^r)^*A\to A,\]
and hence a class function $\ch^{(q^r)}_{A,\varphi^{(r)}}$ on $\G^{F^r}$, which is $F$-invariant (see Lemma~\ref{lem:Finv} below). To distinguish the two, we write $\ch^{(q)}_{A,\varphi}=\ch_{A,\varphi}$. At a point $g\in G$, each factor $(F^k)^*\varphi$ induces $\varphi_{i,g}$, so $(\varphi^{(r)})_{i,g}=(\varphi_{i,g})^r$. Hence, if $\alpha_{i,1},\dots,\alpha_{i,n_i}$ are the eigenvalues of $\varphi_{i,g}$, counted with multiplicity, then
\begin{equation}\label{eq:eigen}
\ch^{(q)}_{A,\varphi}(g)=\sum_i(-1)^i\sum_{k}\alpha_{i,k},\qquad \ch^{(q^r)}_{A,\varphi^{(r)}}(g)=\sum_i(-1)^i\sum_k\alpha_{i,k}^r\qquad(g\in G).
\end{equation}
There is no such relation at points of $\G^{F^r}$ outside $G$.

\emph{Normalization.} Replacing $\varphi$ by $c\varphi$ multiplies $\ch^{(q)}_{A,\varphi}$ by $c$ but $\ch^{(q^r)}_{A,\varphi^{(r)}}$ by $c^r$, so we need a normalization. We fix a square root $q^{1/2}$ of $q$ in $\Qlb$, identified with a square root of $q$ in $\mathbb C$, and put $(q^r)^{1/2}=(q^{1/2})^r$. Let $d=\dim\operatorname{supp}A$, and let $Y\subseteq\operatorname{supp}A$ be the open dense subset $Y_{(\Lb,\Sigma)}$ of \cite[I, 3.11]{L85}, on which $\mathcal H^{-d}A$ restricts to an irreducible local system. Lusztig \cite[V, 25.1]{L85} chooses an isomorphism $\varphi_A\colon F^*A\to A$ such that, for every $n\ge1$ and every $y\in Y^{F^n}$, the eigenvalues of $(\varphi_A^{(n)})_{-d,y}$ on $\mathcal H^{-d}_yA$ are $q^{n(\dim\G-d)/2}$ times roots of unity, with $\varphi_A^{(n)}$ as above; its existence follows from \cite[III, 14.2(a)]{L85}. Since $Y^{F^n}\neq\varnothing$ for some $n$, this determines $\varphi_A$ up to a root of unity. With these choices, the values of $\ch_{A,\varphi_A}$ are cyclotomic integers, i.e.\ they lie in $\Q^{\mathrm{ab}}\cap\Zb$ \cite[V, 25.6(a)]{L85}; the integrality, which is stated there without a detailed proof, is proved in Theorem~\ref{thm:integral}. The functions $\ch_{A,\varphi_A}$, with $A$ running over the isomorphism classes of $F$-stable character sheaves, form an orthonormal basis of the space of class functions on $G$ \cite[V, 25.2, 25.7]{L85}. Here the inner product is defined using the automorphism of $\Q^{\mathrm{ab}}$ that inverts roots of unity \cite[V, 25.6(b)]{L85}, that is, using complex conjugation as above. (In \cite{L85} this is proved under a mild restriction on $p$, which is needed only for the cleanness of cuspidal character sheaves; cleanness is now known in general \cite{L12}.)

\begin{defn}\label{defn:normalized}
An isomorphism $\varphi\colon F^*A\to A$ is \emph{normalized} if $\varphi=c\varphi_A$ with $\varphi_A$ as in \cite[V, 25.1]{L85} and $c$ a root of unity.
\end{defn}

Thus $\varphi$ is normalized if and only if it has the eigenvalue property of \cite[V, 25.1]{L85}. In that case $\varphi^{(r)}$ is normalized over $\F_{q^r}$ as well, since $(\varphi^{(r)})^{(n)}=\varphi^{(rn)}$ for all $n\ge1$, so that the eigenvalue property for $F^r$ is part of the eigenvalue property for $F$. In particular, $\|\ch^{(q)}_{A,\varphi}\|=\|\ch^{(q^r)}_{A,\varphi^{(r)}}\|=1$, by \cite[V, 25.7]{L85} over $\F_q$ and over $\F_{q^r}$, since $c$ is a root of unity.

\begin{rem} \label{rem:cuspidal} Assume that $A$ is a cuspidal character sheaf. Then $\operatorname{supp}A=\overline{Y}$, where $Y=Z^\circ(\G)\cdot C$ for an $F$-stable conjugacy class $C$ of $\G$. Moreover, $A$ is clean \cite{L12}: its stalks vanish outside $Y$, and on $Y$ only $\mathcal H^{-d}A$ is non-zero. Hence, if $\varphi$ is normalized, all the eigenvalues $\alpha_{i,k}$ in \eqref{eq:eigen} are of the form $q^{(\dim\G-d)/2}\zeta$ with $\zeta$ a root of unity. In particular they are algebraic integers. For non-cuspidal $A$ and normalized $\varphi$, the eigenvalues are still algebraic integers, but the proof requires Deligne's integrality theorem; see Theorem~\ref{thm:integral} in the Appendix.
\end{rem}

\begin{lem}\label{lem:Finv}
Let $A$ be an $F$-stable character sheaf and $\varphi\colon F^*A\to A$ an isomorphism. Then $\ch^{(q^r)}_{A,\varphi^{(r)}}$ is an $F$-invariant class function on $\G^{F^r}$. In particular, $\gl_r$ can be applied to it.
\end{lem}

\begin{proof}
For any $x\in\G$, the isomorphism $\varphi$ induces linear maps $\varphi_{i,x}\colon\mathcal H^i_{F(x)}A\to\mathcal H^i_xA$; for $x\in G$ these are the maps $\varphi_{i,x}$ of \S\ref{ss:charfun}. Let $x\in\G^{F^r}$. Then
\[(\varphi^{(r)})_{i,x}=\varphi_{i,x}\circ\varphi_{i,F(x)}\circ\dots\circ\varphi_{i,F^{r-1}(x)}.\]
Writing $X=\varphi_{i,x}$ and $X'=\varphi_{i,F(x)}\circ\dots\circ\varphi_{i,F^{r-1}(x)}$, we obtain $(\varphi^{(r)})_{i,x}=XX'$ and, since $F^r(x)=x$, also $(\varphi^{(r)})_{i,F(x)}=X'X$. Since $XX'$ and $X'X$ have the same trace, we conclude
that $\ch^{(q^r)}_{A,\varphi^{(r)}}(F(x))=\ch^{(q^r)}_{A,\varphi^{(r)}}(x)$.
\end{proof}

After these preparations, we can now state:

\begin{conj}\label{conj:BC}
There is a constant $D$, depending only on the root datum of $\G$, such that every $F$-stable character sheaf $A$ has a normalized $\varphi_A$ with
\[\gl_r\bigl(\ch^{(q^r)}_{A,\varphi_A^{(r)}}\bigr)=\ch^{(q)}_{A,\varphi_A}\qquad\text{for all primes }r>D\text{ with }r\equiv1\pmod e.\]
\end{conj}

\begin{rem}\label{rem:conj}
(1) Every prime divisor of $|G|$ divides $e$, so $r\equiv1\pmod e$ implies $r\nmid|G|$. The congruence also ensures that $g^r=g$ for all $g\in G$, and that $\theta^r=\theta$ for every linear character $\theta$ of $T=\T^F$, for an $F$-stable torus $\T$. Without it, the conjecture needs modifications, such as a constant factor: for $\SL_2$ the constant is a Legendre symbol (Proposition~\ref{prop:sl2-general}). If the identity holds for $\varphi_A$ and for $c\varphi_A$, with $c$ a root of unity, then $c^{r-1}=1$ for all large primes $r\equiv1\pmod e$, and hence $c\in\mu_{e'}$ by Dirichlet's theorem, where $e'$ is the least common multiple of $2$ and $e$ (note that $r$ is odd). So $\varphi_A$ is unique up to $\mu_{e'}$; of course, $e'=e$ unless $|G|$ is odd.

(2) By Lemma~\ref{lem:restriction}, the conjecture predicts that $\Res_G\ch^{(q^r)}_A\equiv\ch^{(q)}_A$ modulo $r$, whenever $\ch^{(q^r)}_A$ is a combination of irreducible characters with $r$-integral coefficients. In this form it generalizes the Hartley--Turull congruence (Proposition~\ref{prop:HT}).
\end{rem}

\begin{rem}[Base change of characteristic functions]\label{rem:BC}
Let $A$ be an $F$-stable character sheaf with normalized $\varphi_A$. Write $\ch=\ch^{(q)}_{A,\varphi_A}$ and $\ch'=\ch^{(q^r)}_{A,\varphi_A^{(r)}}$, and let $V$, $V'$ be as in \S\ref{ss:descent}, for $\Gamma=\G^{F^r}$ and $\sigma=F$. A priori, $\ch'$ may have a non-zero component in $V'$, which $\gl_r$ does not see; the conjecture only says that $\pi_V(\ch')=\BC_r(\ch)$. However, we have $\|\ch'\|=1$, as noted after Definition~\ref{defn:normalized}. So, if the conjecture holds for $A$, then, since $\BC_r$ is an isometry, $\|\pi_V(\ch')\|=\|\ch\|=1=\|\ch'\|$, so $\ch'\in V$, and hence
\[\ch^{(q^r)}_{A,\varphi_A^{(r)}}=\BC_r\bigl(\ch^{(q)}_{A,\varphi_A}\bigr),\]
that is, \emph{base change maps characteristic functions to characteristic functions.} This is not automatic. Both $\dim V$ and the number of $F$-stable character sheaves are equal to $|\Irr(G)|$, by Glauberman's theorem and \cite[V, 25.2]{L85}. But we do not know a direct proof that the functions $\ch^{(q^r)}_A$ span~$V$.
\end{rem}

\section{Deligne--Lusztig characters and Lusztig's comparison theorem}\label{sec:DL}

In this section we consider character sheaves obtained by induction. Using a recent theorem of Cotner, we show that the conjecture holds for Deligne--Lusztig characters; this gives an exact form of the Hartley--Turull congruence (Proposition~\ref{prop:HT}). For general induced complexes, the conjecture turns out to be equivalent to Lusztig's comparison theorem, provided that it holds for the cuspidal character sheaves (Theorem~\ref{thm:reduction}).

\begin{abs} {\bf Cotner's theorem.}\label{ss:HT} Cotner \cite[Thm.~1.2]{Co26} proved that there is a constant $D_\G$, depending only on the root datum, such that for every prime $r>D_\G$ with $r\nmid|G|$, base change commutes with Lusztig induction $R^G_L$ from every $F$-stable Levi subgroup $\Lb$. The same holds for Lusztig restriction ${}^*R^G_L$. An important ingredient in Cotner's proof
is the fact that twisted induction does not depend on the parabolic subgroup
used to define $R_L^G$; see \cite{GRV26}. We shall use Cotner's theorem
in the following form.
\end{abs}

\begin{lem}\label{lem:commute}
Let $r>D_\G$ be a prime with $r\nmid|G|$, and let $\Lb$ be an $F$-stable
Levi subgroup of $\G$. Then, for every $F$-invariant class function $\gamma$
on $\Lb^{F^r}$, the class function $R_{\Lb^{F^r}}^{\G^{F^r}}(\gamma)$ is
$F$-invariant, and
\[\gl_r\bigl(R^{\G^{F^r}}_{\Lb^{F^r}}(\gamma)\bigr)=R^G_L\bigl(\gl_r(\gamma)
\bigr).\]
\end{lem}

\begin{proof}
Since $F(\Lb)=\Lb$ and $R^{\G^{F^r}}_{\Lb^{F^r}}$ does not depend on the
choice of the parabolic subgroup \cite{GRV26}, the map
$R^{\G^{F^r}}_{\Lb^{F^r}}$ commutes with the action of $F$ on class
functions; so $R_{\Lb^{F^r}}^{\G^{F^r}}(\gamma)$ is $F$-invariant. Let
$V_\Lb\oplus V_\Lb'$ and $V_\G\oplus V_\G'$ be the decompositions of
\S\ref{ss:descent} for $\Lb^{F^r}$ and for $\G^{F^r}$, respectively, with
$\sigma=F$. Since both sides of the asserted identity are linear in
$\gamma$, it suffices to consider the cases $\gamma\in V_\Lb$ and
$\gamma\in V_\Lb'$.

Let $\gamma\in V_\Lb$. Then $\gamma=\BC_r(f)$, where $f=\gl_r(\gamma)$
is a class function on $L$. By Cotner's theorem, $R^{\G^{F^r}}_{\Lb^{F^r}}
(\BC_r(f))=\BC_r(R^G_L(f))$, which lies in $V_\G$. Since $\gl_r$ is the
inverse of $\BC_r$ on $V_\G$, we obtain $\gl_r(R^{\G^{F^r}}_{\Lb^{F^r}}
(\gamma))=R^G_L(f)=R^G_L(\gl_r(\gamma))$.

Now let $\gamma\in V_\Lb'$; then $\gl_r(\gamma)=0$. Since $V_\Lb'$ is
orthogonal to $V_\Lb$, the image of the base change map $\BC_r$ for
$\Lb$, we obtain, for every class function $f$ on $G$, using the base
change map $\BC_r$ for $\G$ and Cotner's theorem for Lusztig restriction:
\[ \langle R_{\Lb^{F^r}}^{\G^{F^r}}(\gamma),\BC_r(f)\rangle=\langle
\gamma,{}^*R_{\Lb^{F^r}}^{\G^{F^r}}(\BC_r(f))\rangle=\langle \gamma,
\BC_r({}^*R_L^G(f))\rangle=0.\]
So $R_{\Lb^{F^r}}^{\G^{F^r}}(\gamma)$, which is $F$-invariant, is
orthogonal to $V_\G$, the image of $\BC_r$ for $\G$, and hence lies in
$V_\G'$. Consequently, $\gl_r(R_{\Lb^{F^r}}^{\G^{F^r}}(\gamma))=0=
R_L^G(\gl_r(\gamma))$.
\end{proof}

\begin{prop}\label{prop:HT}
Let $r>D_\G$ be a prime with $r\nmid|G|$, let $\T$ be an $F$-stable maximal torus, and let $\theta$ be an $F$-invariant linear character of $\T^{F^r}$. Then
\[\gl_r\bigl(R^{\G^{F^r}}_{\T^{F^r}}(\theta)\bigr)=R^G_T(\Res\theta),\qquad\text{hence}\qquad \Res_G R^{\G^{F^r}}_{\T^{F^r}}(\theta)\equiv R^G_T(\Res\theta)\pmod r.\]
In particular $Q_{\T,F}(u)\equiv Q_{\T,F^r}(u)\pmod r$ for unipotent $u\in G$.
\end{prop}

\begin{proof}
For a torus, $\gl_r(\theta)=\Res\theta$: the extension of $\theta$ to $\T^{F^r}\rtimes\langle F\rangle$ that is trivial on $F$ is canonical. Now apply Lemma~\ref{lem:commute} and Lemma~\ref{lem:restriction}, and evaluate at $u$ with $\theta=1$.
\end{proof}

The first identity is an exact form of \cite[Lemma~6.11]{HT94}, and the last congruence is \cite[Condition~6.9]{HT94}, for large $r$. The congruence for all $r\nmid|\G^{F^r}|$ is proved by \cite{Ge20}. The point of Conjecture~\ref{conj:BC} is to extend the \emph{identity} to all character sheaves, including the cuspidal ones, which are not induced.

\begin{abs} {\bf Lusztig's comparison theorem.}\label{ss:comparison}
Let $\Lb$ be an $F$-stable Levi subgroup of a parabolic subgroup $\mathbf P$ (not necessarily $F$-stable), $A_0$ an $F$-stable cuspidal character sheaf on $\Lb$ with normalized $\varphi_0$, and $K=\operatorname{ind}_{\mathbf P}^\G A_0$ the induced complex with the induced isomorphism $\varphi$. Lusztig's comparison theorem \cite[Thm.~1.14, Prop.~9.2]{L90} states
\begin{equation}\label{eq:main}
\ch_{K,\varphi}=R^G_L\bigl(\ch_{A_0,\varphi_0}\bigr).
\end{equation}
The left-hand side is defined geometrically, and the right-hand side by Lusztig induction, i.e.\ representation-theoretically. Restricted to unipotent elements, \eqref{eq:main} identifies the two kinds of generalized Green functions described in the introduction. Lusztig proved \eqref{eq:main} for $q\ge q_0$, with $q_0$ depending only on the root datum. His assumption that $p$ is almost good was needed only for the cleanness of cuspidal character sheaves, which is now known in general \cite{L12}; see also the comments in \cite[pp.~44--46]{L17}. Shoji proved \eqref{eq:main} for all $q$ when $Z(\G)$ is connected \cite{Sh95,Sh96}. (Here again, the assumption on $p$ is no longer needed, as mentioned in 
the remarks following \cite[Thm.~2.7]{Ge19}.)
\end{abs}

\begin{thm}\label{thm:reduction}
Fix $q$, an $F$-stable cuspidal datum $(\Lb,A_0)$ with normalized $\varphi_0$, and the induced complex $K$ with the induced isomorphism $\varphi$. Let $r$ be a prime with $r>D_\G$, $r\nmid|G|$ and $q^r\ge q_0$.
\begin{enumerate}[label=(\alph*)]
\item We have $\gl_r(\ch^{(q^r)}_{K,\varphi^{(r)}})=R^G_L\bigl(\gl_r(\ch^{(q^r)}_{A_0,\varphi_0^{(r)}})\bigr)$.
\item Suppose that $\gl_r(\ch^{(q^r)}_{A_0,\varphi_0^{(r)}})=\ch^{(q)}_{A_0,\varphi_0}$. Then \eqref{eq:main} holds for $(\Lb,A_0)$ over $\F_q$ if and only if $\gl_r(\ch^{(q^r)}_{K,\varphi^{(r)}})=\ch^{(q)}_{K,\varphi}$.
\end{enumerate}
\end{thm}

\begin{proof}
(a) The isomorphism $\varphi^{(r)}\colon(F^r)^*K\to K$ is the one induced by $\varphi_0^{(r)}$, since induction is compatible with composition of isomorphisms. Since $q^r\ge q_0$, Lusztig's theorem \eqref{eq:main} holds over $\F_{q^r}$, so $\ch^{(q^r)}_{K,\varphi^{(r)}}=R^{\G^{F^r}}_{\Lb^{F^r}}(\ch^{(q^r)}_{A_0,\varphi_0^{(r)}})$. The function $\ch^{(q^r)}_{A_0,\varphi_0^{(r)}}$ is $F$-invariant by Lemma~\ref{lem:Finv}. So Lemma~\ref{lem:commute} gives (a).

(b) By (a) and the assumption, $\gl_r(\ch^{(q^r)}_{K,\varphi^{(r)}})=R^G_L(\ch^{(q)}_{A_0,\varphi_0})$. So $\gl_r(\ch^{(q^r)}_{K,\varphi^{(r)}})=\ch^{(q)}_{K,\varphi}$ holds if and only if $R^G_L(\ch^{(q)}_{A_0,\varphi_0})=\ch^{(q)}_{K,\varphi}$, which is \eqref{eq:main} over $\F_q$.
\end{proof}

We note that the condition in (b) concerning the effect of $\gl_r$ on the characteristic functions of induced complexes follows from Conjecture~\ref{conj:BC} by a general argument: with a few technical adjustments (concerning the choice of $r$), one just needs to reverse the argument in the step ``Constituents'' of the proof of Theorem~\ref{thm:general} below. Further details will be discussed in \cite{partII}.

\section{A general theorem}\label{sec:general}

In this section we prove the conjecture when $p$ and $q$ are large, for a suitable set of primes~$r$. The strategy is as follows. For a single character sheaf, two congruences modulo $r$ together with a bound on denominators force the identity of the conjecture (Proposition~\ref{prop:integrality}). For cuspidal character sheaves, the bound on denominators is provided by \cite{Ge03}. The remaining character sheaves are then handled by Theorem~\ref{thm:reduction} and by decomposing induced complexes.

The following criterion turns two congruences into an identity; note that the result, and the subsequent corollary, do not require any assumptions on~$p$ or~$q$. We assume that the reader is familiar with basic notions concerning the splitting of primes and ramification in algebraic number fields; a useful reference is \cite[Chap.~I]{Neuk}.

\begin{prop}\label{prop:integrality}
Let $A$ be an $F$-stable character sheaf with a normalized isomorphism $\varphi\colon F^*A\to A$, and let $r$ be a prime with $r\nmid|G|$. Suppose that there are an integer $M\ge1$ and a number field $\mathbb K\subseteq\Q^{\mathrm{ab}}$ in which $r$ splits completely, such that the values of $\ch^{(q)}_{A,\varphi}$ lie in $\mathbb K$, and such that $M\langle\ch^{(q)}_{A,\varphi},\psi\rangle$ and $M\langle\ch^{(q^r)}_{A,\varphi^{(r)}},\rho\rangle$ lie in the ring of integers $\mathcal O_{\mathbb K}$ for all $\psi\in\Irr(G)$ and $\rho\in\Irr(\G^{F^r})$. If $r>2M$, then $\gl_r(\ch^{(q^r)}_{A,\varphi^{(r)}})=\ch^{(q)}_{A,\varphi}$.
\end{prop}

\begin{proof}
Write $\ch=\ch^{(q)}_{A,\varphi}$, $\ch'=\ch^{(q^r)}_{A,\varphi^{(r)}}$ and set
\[\gamma:=\gl_r(\ch')-\ch=\sum_{\psi\in\Irr(G)}b_\psi\psi\qquad\text{where }b_\psi\in\mathbb C.\]
We want to show that $\gamma=0$, that is, $b_\psi=0$ for all $\psi$.

\emph{First step:} We claim that $Mb_\psi\in\mathcal O_{\mathbb K}$ for
all $\psi$. This is seen as follows. Since $\ch'$ is $F$-invariant
(Lemma~\ref{lem:Finv}), we have $\langle\ch',\rho\rangle=\langle\ch',
\rho\circ F\rangle$ for all $\rho\in \Irr(\G^{F^r})$. Hence
\[\ch'=\sum_{\rho}a_\rho\rho+\sum_{\mathcal O}a_{\mathcal O}\,\Sigma_{\mathcal O},\]
where the first sum runs over the $F$-stable $\rho\in\Irr(\G^{F^r})$, the second sum runs over the $F$-orbits $\mathcal O$ of length $r$ on $\Irr(\G^{F^r})$, $\Sigma_{\mathcal O}$ denotes the sum of the characters in $\mathcal O$, and $a_\rho=\langle\ch',\rho\rangle$, $a_{\mathcal O}=\langle\ch',\rho'\rangle$ for any $\rho'\in\mathcal O$. By assumption, $Ma_\rho$ and $Ma_{\mathcal O}$ lie in $\mathcal O_{\mathbb K}$. By the definition of $\gl_r$ (\S\ref{ss:descent}),
\[\gl_r(\ch')=\sum_{\rho}a_\rho\varepsilon_\rho\rho^*.\]
Since $\rho\mapsto\rho^*$ is a bijection from the $F$-stable irreducible characters of $\G^{F^r}$ onto $\Irr(G)$, for each $\psi\in\Irr(G)$ there is a unique $F$-stable $\rho$ with $\rho^*=\psi$, and then $b_\psi=\varepsilon_\rho a_\rho-\langle\ch,\psi\rangle$. Both $Ma_\rho$ and $M\langle\ch,\psi\rangle$ lie in $\mathcal O_{\mathbb K}$ by assumption, so $Mb_\psi\in\mathcal O_{\mathbb K}$.

Let $g\in G$, and let $\mathfrak r$ be a prime ideal of $\Zb$ above $r$. Since $r$ splits completely in $\mathbb K$, the residue field $\mathcal O_{\mathbb K}/(\mathfrak r\cap\mathcal O_{\mathbb K})$ has $r$ elements, so $x^r\equiv x\pmod{\mathfrak r}$ for all $x\in\mathcal O_{\mathbb K}$.

\emph{Glauberman congruence.} By Lemma~\ref{lem:restriction}, we have $\Res_G\rho-\varepsilon_\rho\rho^*=r\beta_\rho$ for each $F$-stable $\rho$, with a character $\beta_\rho$ of $G$, and $\Res_G\Sigma_{\mathcal O}=r\Res_G\rho'$ for each orbit $\mathcal O$ and $\rho'\in\mathcal O$. Hence
\[\Res_G(M\ch')-\gl_r(M\ch')=r\Bigl(\sum_\rho Ma_\rho\,\beta_\rho+\sum_{\mathcal O}Ma_{\mathcal O}\Res_G\rho'\Bigr)\]
is $r$ times an $\mathcal O_{\mathbb K}$-linear combination of characters of $G$. Since character values are algebraic integers, it follows that
\[M\gl_r(\ch')(g)\equiv M\ch'(g)\pmod{\mathfrak r}.\]

\emph{Geometric congruence.} Let $\alpha_{i,k}$ be the eigenvalues of $\varphi_{i,g}$ as in \eqref{eq:eigen}. They are algebraic integers by Theorem~\ref{thm:integral} in the Appendix, since $\varphi$ is normalized. By \eqref{eq:eigen}, and because the $r$-th power map is additive on $\Zb/r\Zb$ and $(-1)^r=-1$ (note that $r$ is odd, since $r>2M\ge2$),
\[\ch'(g)=\sum_i(-1)^i\sum_k\alpha_{i,k}^r\equiv\Bigl(\sum_i(-1)^i\sum_k\alpha_{i,k}\Bigr)^r=\ch(g)^r\pmod{r\Zb}.\]
Moreover, $\ch(g)$ is an algebraic integer, and it lies in $\mathbb K$ by assumption. So $\ch(g)\in\mathcal O_{\mathbb K}$, and $\ch(g)^r\equiv\ch(g)\pmod{\mathfrak r}$. Hence $\ch'(g)\equiv\ch(g)\pmod{\mathfrak r}$.

\emph{Divisibility by $r$.} Combining the two congruences obtained above, we conclude that
\[M\gamma(g)\equiv0\pmod{\mathfrak r}\qquad\text{for all $g\in G$ and all $\mathfrak r\mid r$}.\]
Now $|G|\cdot Mb_\psi=\sum_{g\in G}M\gamma(g)\overline{\psi(g)}$ lies in $\mathfrak r$, since the values $\overline{\psi(g)}$ are algebraic integers. As $|G|\notin\mathfrak r$, we get $Mb_\psi\in\mathfrak r\cap\mathcal O_{\mathbb K}$. Every prime ideal of $\mathcal O_{\mathbb K}$ above $r$ is of the form $\mathfrak r\cap\mathcal O_{\mathbb K}$, and since $r$ is unramified in $\mathbb K$, the ideal $r\mathcal O_{\mathbb K}$ is the product, and hence the intersection, of these prime ideals. Thus $Mb_\psi\in r\mathcal O_{\mathbb K}$.

\emph{A bound on the coefficients.} Let $\tau$ be an automorphism of $\Q^{\mathrm{ab}}$. The values of $\ch$ lie in $\mathbb K\subseteq\Q^{\mathrm{ab}}$ by assumption. The values of $\ch'$ lie in $\Q^{\mathrm{ab}}$ as well, since, by the first step, $\ch'$ is a linear combination of irreducible characters with coefficients in $M^{-1}\mathcal O_{\mathbb K}$. So $\tau$ can be applied to $\ch$ and $\ch'$. Now $\tau$ commutes with $\gl_r$ (\S\ref{ss:descent}) and preserves the norms of $\ch$ and $\ch'$, since these are equal to~$1$ (see the remarks following Definition~\ref{defn:normalized} and the conventions at the beginning of \S\ref{sec:conj}). Hence $\tau\gamma=\gl_r(\tau\ch')-\tau\ch$ and
\[\|\tau\gamma\|\le\|\gl_r(\tau\ch')\|+\|\tau\ch\|\le\|\tau\ch'\|+\|\tau\ch\|=2,\]
by \eqref{eq:norm}. On the other hand, $\tau\gamma=\sum_\psi\tau(b_\psi)\,(\tau\circ\psi)$, where $\psi\mapsto\tau\circ\psi$ is a permutation of $\Irr(G)$. Since $\Irr(G)$ is an orthonormal basis, $\|\tau\gamma\|^2=\sum_\psi|\tau(b_\psi)|^2$. Hence $|\tau(b_\psi)|\le2$, that is,
\[|\tau(Mb_\psi)|\le2M<r\qquad\text{for all $\psi$ and all automorphisms $\tau$ of $\Q^{\mathrm{ab}}$.}\]

\emph{Conclusion.} Suppose that $Mb_\psi\neq0$ for some $\psi$. Since $Mb_\psi\in r\mathcal O_{\mathbb K}$, the element $y=r^{-1}Mb_\psi$ is a non-zero element of $\mathcal O_{\mathbb K}$. Its norm $N_{\mathbb K/\Q}(y)=\prod_\sigma\sigma(y)$, where $\sigma$ runs over the embeddings $\mathbb K\to\mathbb C$, is a non-zero integer. So $|\sigma(y)|\ge1$ for some $\sigma$. Since $\mathbb K\subseteq\Q^{\mathrm{ab}}$, the extension $\mathbb K/\Q$ is Galois, and $\sigma$ is the restriction of an automorphism $\tau$ of $\Q^{\mathrm{ab}}$. Then $|\tau(Mb_\psi)|=r|\sigma(y)|\ge r$, contradicting the bound above. Hence $b_\psi=0$ for all $\psi$, that is, $\gamma=0$.
\end{proof}

The integrality of the eigenvalues used in the step ``Geometric congruence'' is elementary for cuspidal $A$ (Remark~\ref{rem:cuspidal}), which is the only case needed in Section~\ref{sec:tables}; in general it rests on Theorem~\ref{thm:integral}, whose proof uses Deligne's integrality theorem from \cite{SGA7}. When we have some control over the decomposition of a characteristic function into irreducible characters, Proposition~\ref{prop:integrality} takes the following simple form.

\begin{cor}\label{cor:explicit}
Let $A$ be an $F$-stable character sheaf with normalized $\varphi$, and let $r$ be a prime with $r\equiv1\pmod e$. Suppose that there is an integer $M\ge1$ with $r>2M$ such that $\ch^{(q)}_{A,\varphi}$ and $\ch^{(q^r)}_{A,\varphi^{(r)}}$ are linear combinations of irreducible characters with coefficients in $M^{-1}\Z[\mu_e]$. Then $\gl_r(\ch^{(q^r)}_{A,\varphi^{(r)}})=\ch^{(q)}_{A,\varphi}$.
\end{cor}

\begin{proof}
We apply Proposition~\ref{prop:integrality} with $\mathbb K=\Q(\mu_e)$. The values of $\ch^{(q)}_{A,\varphi}$ lie in $\mathbb K$, since the coefficients lie in $M^{-1}\Z[\mu_e]$ and the values of the irreducible characters of $G$ lie in $\Q(\mu_e)$. Finally, we have $r\nmid|G|$ by Remark~\ref{rem:conj}(1), and the prime~$r$ splits completely in $\mathbb K$ since $r\equiv1\pmod e$ (see, e.g., \cite[Chap.~I, Cor.~(10.4)]{Neuk}).
\end{proof}

\begin{rem}\label{rem:exact}
It may seem surprising that Proposition~\ref{prop:integrality} and Corollary~\ref{cor:explicit} give an exact identity, and not just an identity up to a sign or a root of unity. The proof combines two congruences modulo $r$ at the elements of $G$. The first holds for the individual irreducible characters, with their Glauberman signs; it comes from Glauberman's theory (Lemma~\ref{lem:restriction}). The second holds for the characteristic functions as a whole; it comes from geometry: at a point $g\in G$, the isomorphism $\varphi^{(r)}$ acts on the stalks by the $r$-th powers of $\varphi$, see \eqref{eq:eigen}. The second congruence depends on the specific isomorphism $\varphi^{(r)}$. If $\ch^{(q^r)}_{A,\varphi^{(r)}}$ were replaced by $c\,\ch^{(q^r)}_{A,\varphi^{(r)}}$ for a root of unity $c\not\equiv1\pmod{\mathfrak r}$, it would fail. It also uses that $r$ splits completely in a field containing the values of $\ch^{(q)}_{A,\varphi}$; in Corollary~\ref{cor:explicit} this is ensured by $r\equiv1\pmod e$. For other primes $r$, the same argument leads to an identity with a Galois twist of the values of $\ch^{(q)}_{A,\varphi}$; for $\SL_2$, this twist is the Legendre symbol in Proposition~\ref{prop:sl2-general} (see Remark~\ref{rem:sl2}(1)).
\end{rem}

\begin{thm}\label{thm:general}
Let $\G$ be connected reductive with simply connected derived subgroup. There are integers $p_0,q_0,D,N\ge1$, depending only on the root datum of $\G$, with the following property. If $p\ge p_0$ and $q\ge q_0$, then every $F$-stable character sheaf $A$ on $\G$ has a normalized $\varphi_A$ such that
\[\gl_r\bigl(\ch^{(q^r)}_{A,\varphi_A^{(r)}}\bigr)=\ch^{(q)}_{A,\varphi_A}\qquad\text{for all primes }r>D\text{ with }r\equiv1\pmod{Ne}.\]
\end{thm}

So Conjecture~\ref{conj:BC} holds for $p$ and $q$ large, with the congruence $r\equiv1\pmod e$ strengthened to $r\equiv1\pmod{Ne}$. With $r\equiv1\pmod e$ alone, the same method gives the identity up to a Galois twist of the values. This twist vanishes whenever $\ch_{A,\varphi_A}$ takes values in $\Q(\mu_e)$. We return to this in \cite{partII}.

\begin{proof}
We first fix the constants, then treat cuspidal character sheaves, induced complexes, and finally their constituents.

\emph{Constants.} Every $F$-stable Levi subgroup $\Lb$ again has simply connected derived subgroup (see, e.g., \cite[Prop.~12.14]{MaTe}). We choose $p_0$ so that $p$ is good for $\G$ and Lusztig's results on generalized Gelfand--Graev characters \cite{L92a} apply to all the reductive groups $\mathbf H$ attached in \cite[2.7]{Ge03} to the cuspidal pairs of the $F$-stable Levi subgroups of $\G$. We choose $q_0$, at least as large as in \S\ref{ss:comparison}, so that \eqref{eq:main} \cite{L90} and \cite[7.6]{L92a} hold for $q\ge q_0$. Take $N$ to be $4$ times the product of the following numbers:
\begin{itemize}
\item the exponents of the groups $Z_{\mathbf H}/Z^\circ_{\mathbf H}$ and $A_{\mathbf H}(u_1)\rtimes\langle F\rangle$ attached as in \cite[2.7]{Ge03} to the cuspidal pairs of all $\Lb$;
\item the exponents of the groups $W'\rtimes\langle\gamma\rangle$, where $W'$ runs over the relative Weyl groups $W_\G(\Lb,A_0)$, and $\gamma$ is the automorphism of $W'$ induced by $F$.
\end{itemize}
Take $D$ larger than Cotner's constant $D_\G$ and than $2|A_\Lb(g_0)|$ for all cuspidal supports, with $g_0$ as in the next paragraph. Let $r>D$ be a prime with $r\equiv1\pmod{Ne}$, and put $\mathbb K=\Q(\mu_{Ne})$. Then $r$ splits completely in $\mathbb K$, and $q^r\ge q_0$.

\emph{Cuspidal character sheaves.} Let $A_0$ be an $F$-stable cuspidal character sheaf on $\Lb$, with support containing $g_0=s_0u_1\in\Lb^F$. Let $\varphi_0$ be the normalization of \cite[2.7]{Ge03}, \cite[V, 25.5]{L85}. Now, \cite[Thm.~2.10]{Ge03}, which rests on \cite[7.6]{L92a}, shows that $|A_\Lb(g_0)|\cdot\ch_{A_0,\varphi_0}$ is a combination of irreducible characters with coefficients in $\Z[\mu_N]\subseteq\mathcal O_{\mathbb K}$. This holds over $\F_q$ and over $\F_{q^r}$. Let $d_0=\dim\operatorname{supp}A_0$. Since $A_0$ is clean and its stalk at $g_0$ is non-zero, $g_0$ lies in the piece $Y_0=Z^\circ(\Lb)\cdot C_0$ of Remark~\ref{rem:cuspidal}, and $\varphi_0$ acts on this stalk by $q^{(\dim\Lb-d_0)/2}$ times roots of unity in $\mu_{Ne}$. Comparing with \cite[V, 25.1]{L85} at $g_0\in Y_0^F$, we see that $\varphi_0$ is normalized, as required in Proposition~\ref{prop:integrality}. Similarly, $\varphi_0^{(r)}$ differs from the normalization of \cite[2.7]{Ge03} over $\F_{q^r}$ by a root of unity in $\mu_{Ne}\subseteq\mathcal O_{\mathbb K}$, since both act on the stalk at $g_0$ by $(q^r)^{(\dim\Lb-d_0)/2}$ times roots of unity in $\mu_{Ne}$. Hence $|A_\Lb(g_0)|\langle\ch^{(q^r)}_{A_0,\varphi_0^{(r)}},\rho\rangle\in\mathcal O_{\mathbb K}$ for all $\rho\in\Irr(\Lb^{F^r})$. Moreover, the values of $\ch_{A_0,\varphi_0}$ lie in $\mathbb K$, since the values of the irreducible characters of $\Lb^F$ lie in $\Q(\mu_e)\subseteq\mathbb K$. Proposition~\ref{prop:integrality}, applied to $\Lb$ with $M=|A_\Lb(g_0)|$, gives the identity for $A_0$; note that the exponent of $\Lb^F$ divides $e$.

\emph{Induced complexes.} By Theorem~\ref{thm:reduction}(b), with \eqref{eq:main} over $\F_q$, the identity holds for every induced complex $K=\operatorname{ind}A_0$ with the induced isomorphism. This includes the complexes $K_w$ with $\varphi$ twisted by $w\in W'=W_\G(\Lb,A_0)$, which are induced from the twisted forms of $(\Lb,A_0)$. Here the isomorphism $F^*A_{0,w}\to A_{0,w}$ inducing $\varphi_w$ differs from the normalization of \cite[2.7]{Ge03} for $(\Lb_w,A_{0,w})$ by a root of unity $c$. Comparing eigenvalues on the stalk at an $F$-fixed point of the support of $A_{0,w}$, where both isomorphisms act by $q^{(\dim\Lb-d_0)/2}$ times roots of unity whose orders divide $Ne$, we see that $c\in\mu_{Ne}$. Since $r\equiv1\pmod{Ne}$, we have $c^{r-1}=1$, so the identity of the previous step also holds for this isomorphism (cf.\ Remark~\ref{rem:conj}(1)).

\emph{Constituents.} Every $F$-stable character sheaf is a constituent $A_E$ of some induced complex $K$ as above, where $E$ is an $F$-stable irreducible character of the relative Weyl group $W'=W_\G(\Lb,A_0)$ \cite{L85}. Let $\gamma$ be the automorphism of $W'$ induced by $F$, and fix an extension $\tilde E$ of each such $E$ to $W'\rtimes\langle\gamma\rangle$. By \cite[II, 10.4, 10.6]{L85} and \cite[I, 2.17, 5.17]{Sh95}, we have $K\cong\bigoplus_E A_E\otimes V_E$, the sum over all $E\in\Irr(W')$, where $V_E$ affords $E$. The Frobenius map permutes these summands, and the summands with $E$ not $F$-stable do not contribute to characteristic functions. For $F$-stable $E$, the isomorphism $\varphi_w\colon F^*K\to K$ defining the twisted complex $K_w$ ($w\in W'$) restricts to $\varphi_E\otimes(w\gamma)$ on the summand $A_E\otimes V_E$, where $w\gamma$ acts on $V_E$ via $\tilde E$, and $\varphi_E\colon F^*A_E\to A_E$ is normalized. Indeed, let $d=\dim\operatorname{supp}A_E$. On $Y=Y_{(\Lb,\Sigma)}$, the complex $K$ is the local system $\pi_*\bar{\mathcal E}$ of \cite[II, 8.1]{L85}, shifted, and $\dim\G-\dim Y=\dim\Lb-\dim\Sigma$. Since $\varphi_0$ is normalized, the eigenvalues of $\varphi_w^{(n)}$ on the stalks of $K$ at points of $Y^{F^n}$ ($n\ge1$) are $q^{n(\dim\G-d)/2}$ times roots of unity (see Proposition~\ref{prop:Kintegral}, applied to the twisted data, and the proof of Theorem~\ref{thm:integral}). Since $w\gamma$ acts on $V_E$ through the finite group $W'\rtimes\langle\gamma\rangle$, the same holds for $\varphi_E^{(n)}$ on $\mathcal H^{-d}A_E$; cf.\ the proof of \cite[V, 25.6]{L85}. Taking traces gives
\[\ch_{K,\varphi_w}=\sum_E\tilde E(w\gamma)\,\ch_{A_E,\varphi_E}\qquad(w\in W'),\]
see \cite[I, (5.17.1)]{Sh95}, \cite[(4.3)]{Sh96}; here $E$ runs over the $F$-stable irreducible characters of $W'$. Composing, we see that $\varphi_w^{(r)}$ restricts to $\varphi_E^{(r)}\otimes(w\gamma)^r$ on $A_E\otimes V_E$, for $F$-stable $E$. Since $r\equiv1\pmod N$, we have $(w\gamma)^r=w\gamma$ in $W'\rtimes\langle\gamma\rangle$; in particular, $F^r$ induces the same automorphism $\gamma^r=\gamma$ of $W'$. Hence the same formula holds over $\F_{q^r}$:
\[\ch^{(q^r)}_{K,\varphi_w^{(r)}}=\sum_E\tilde E(w\gamma)\,\ch^{(q^r)}_{A_E,\varphi_E^{(r)}}\qquad(w\in W').\]
(A similar passage from $F$ to powers $F^m$, with $m$ in a suitable congruence class, is used by Shoji; see \cite[II, 3.7]{Sh95} and the proof of \cite[Thm.~4.2]{Sh96}.) Now we apply $\gl_r$ to this formula. By the previous step, $\gl_r(\ch^{(q^r)}_{K,\varphi_w^{(r)}})=\ch^{(q)}_{K,\varphi_w}$ for all $w\in W'$. Comparing with the formula over $\F_q$, we obtain
\[\sum_E\tilde E(w\gamma)\Bigl(\gl_r\bigl(\ch^{(q^r)}_{A_E,\varphi_E^{(r)}}\bigr)-\ch^{(q)}_{A_E,\varphi_E}\Bigr)=0\qquad\text{for all }w\in W'.\]
The functions $w\mapsto\tilde E(w\gamma)$ on $W'$, for the various $F$-stable $E$, are linearly independent by the orthogonality relations for extended characters \cite[2.1.10]{GeMa}. Hence $\gl_r(\ch^{(q^r)}_{A_E,\varphi_E^{(r)}})=\ch^{(q)}_{A_E,\varphi_E}$ for all $E$.
\end{proof}

\begin{rem}
(1) The hypothesis that $p$ is large comes from \cite{L92a}. By Taylor's work \cite{Ta16}, it should be possible to weaken it to a mild condition on $p$. The hypothesis that $q$ is large comes from \cite{L90} and \cite{L92a}. Removing it is the problem described in the introduction.

(2) The theorem does not prove \eqref{eq:main} for small $q$, since it uses \eqref{eq:main} over $\F_q$. Its content is that, once Lusztig's theory is available, the Glauberman correspondence is compatible with \emph{all} character sheaves, not only with the Deligne--Lusztig characters.
\end{rem}

\section{Examples}\label{sec:tables}

We now verify the conjecture in three cases: the two cuspidal character sheaves of $\SL_2(\F_q)$, the unique cuspidal character sheaf of $\Sp_4(\F_q)$, and the two cuspidal unipotent character sheaves of a group of type $E_7$. In each case the characteristic function is known explicitly as a linear combination of irreducible characters with coefficients $\pm\frac12$. So Corollary~\ref{cor:explicit} applies with $M=2$, and the only point to check is that the same formula holds over $\F_{q^r}$ for the induced isomorphism. We then go one step further and determine the Glauberman correspondents of the characters involved. For $\SL_2$ and $\Sp_4$ this can be done by elementary means, using the known character tables and Lemma~\ref{lem:detect}; this works for all odd primes $r\nmid|G|$, and shows in particular what happens when $r\not\equiv1\pmod e$. For $E_7$ the correspondents follow from the conjecture together with Glauberman's degree congruence.

In this section $p$ is odd and $Q=q^r$, where $r$ is an odd prime not dividing $|G|$. If $r\equiv1\pmod e$, then $r\equiv1\pmod{4p}$, since $G$ contains elements of order $p$ and of order $4$; in particular $r>4$.

\begin{abs} {\bf The cuspidal character sheaves of $\SL_2$.}\label{ss:sl2}
Let $\G=\SL_2$. The character table of $G=\SL_2(\F_q)$ is printed explicitly in \cite[Table~2.6 (p.~107)]{GeMa}, for example. Put $\delta=(-1)^{(q-1)/2}$, and fix a square root $\sqrt{\delta q}$. Let $N\in G$ be the Jordan matrix of size~$2$ with eigenvalue~$1$, and $N'$ a regular unipotent element of $G$ not conjugate to $N$. Every regular unipotent element of $G$ is conjugate to $N$ or $N'$; the elements $-N$ and $-N'$ represent the remaining classes of non-central, non-semisimple elements. There are two irreducible characters $\xi_1,\xi_2$ of degree $(q+1)/2$ and two irreducible characters $\eta_1,\eta_2$ of degree $(q-1)/2$. The labelling is fixed by the requirements that
\[\xi_1(N)=\omega,\qquad\xi_2(N)=\omega^*,\qquad\eta_1(N)=-\omega^*,\qquad\eta_2(N)=-\omega,\]
where $\omega=\frac12(1+\sqrt{\delta q})$ and $\omega^*=\frac12(1-\sqrt{\delta q})$. In \cite[Table~2.6]{GeMa} these characters are denoted $\psi_+,\psi_+',\psi_-,\psi_-'$. At $N'$ the roles of $\omega$ and $\omega^*$ are interchanged.
\end{abs}

Over $\F_Q$ we have $\delta_Q=(-1)^{(Q-1)/2}=\delta$, since $Q=q^r\equiv q\pmod 4$ for odd $r$. We choose
\[\sqrt{\delta Q}:=\bigl(\sqrt{\delta q}\bigr)^r,\]
which is a square root of $(\delta q)^r=\delta Q$. With this choice we label the characters $\xi^{(Q)}_i,\eta^{(Q)}_i$ of $\SL_2(\F_Q)$ in the same way. They are $F$-stable, since they are determined by their degrees and their values at $N$, and $F(N)=N$. Note that $N\in G$ is also the Jordan matrix in $\SL_2(\F_Q)$. Moreover, $N'$ is not conjugate to $N$ in $\SL_2(\F_Q)$ either, since a non-square of $\F_q$ remains a non-square in $\F_Q$ when $r$ is odd.

Let $A_\pm$ be the two cuspidal character sheaves of $\SL_2$, supported on $\pm$ the regular unipotent class. As in \cite[Example~2.7.27]{GeMa}, we normalize $\varphi$ so that
\begin{equation}\label{eq:sl2}
\ch^{(q)}_{A_+}=\tfrac12\bigl(\xi_1-\xi_2+\eta_1-\eta_2\bigr),\qquad \ch^{(q)}_{A_-}=\tfrac12\bigl(\xi_1-\xi_2-\eta_1+\eta_2\bigr);
\end{equation}
see also \cite[Example~2.2.30]{GeMa}. Thus $\ch^{(q)}_{A_+}$ takes the values $\pm\sqrt{\delta q}$ on $N,N'$, and $\ch^{(q)}_{A_-}$ takes the values $\pm\delta\sqrt{\delta q}$ on $-N,-N'$; both vanish elsewhere. Since $\sqrt{\delta q}$ is $q^{1/2}$ times a fourth root of unity, this is a normalized isomorphism in the sense of Definition~\ref{defn:normalized}. Over $\F_Q$ we use the induced isomorphism. It acts on the stalks at $\pm N,\pm N'$ by the $r$-th powers of the values above. Since $(\sqrt{\delta q})^r=\sqrt{\delta Q}$ and $\delta^r=\delta$, and since characteristic functions of $A_\pm$ for different isomorphisms differ only by a scalar factor, the same formulas \eqref{eq:sl2} hold over $\F_Q$, with the labelling of the $\xi^{(Q)}_i,\eta^{(Q)}_i$ fixed above.

\begin{prop}\label{prop:sl2}
Conjecture~\ref{conj:BC} holds for $A_\pm$: we have $\gl_r(\ch^{(Q)}_{A_\pm})=\ch^{(q)}_{A_\pm}$ for every prime $r\equiv1\pmod e$.
\end{prop}

\begin{proof}
By \eqref{eq:sl2}, over $\F_q$ and over $\F_Q$, both characteristic functions are linear combinations of irreducible characters with coefficients $\pm\frac12$, and the isomorphism is normalized. Since $r>4$, Corollary~\ref{cor:explicit} applies with $M=2$.
\end{proof}

Using the character table, we can say more: we determine the Glauberman correspondents of the characters in \eqref{eq:sl2}, for all odd primes $r\nmid|G|$.

\begin{lem}\label{lem:sl2-corr}
Put $\kappa=\leg{\delta q}{r}$ (Legendre symbol). If $\kappa=1$, then $\gl_r(\xi^{(Q)}_i)=\xi_i$ and $\gl_r(\eta^{(Q)}_i)=\eta_i$ for $i=1,2$. If $\kappa=-1$, then $\gl_r$ interchanges the indices: $\gl_r(\xi^{(Q)}_1)=\xi_2$, $\gl_r(\xi^{(Q)}_2)=\xi_1$, and likewise for $\eta$. In both cases the Glauberman signs are $+1$, and
\[\gl_r\bigl(\xi^{(Q)}_1-\xi^{(Q)}_2\bigr)=\kappa\,(\xi_1-\xi_2),\qquad \gl_r\bigl(\eta^{(Q)}_1-\eta^{(Q)}_2\bigr)=\kappa\,(\eta_1-\eta_2).\]
\end{lem}

\begin{proof}
We use Lemma~\ref{lem:detect} with $\varepsilon=1$, and compare the values at the elements of $G$ using the character table. Let $\mathfrak r$ be a prime of $\Zb$ above $r$.

\emph{Central elements.} The values at $\pm1$ are the degrees, multiplied by $\delta$ or $-\delta$ at $-1$. Since $Q\equiv q\pmod r$ and $\delta_Q=\delta$, the values of $\xi^{(Q)}_i$ and $\xi_i$ at $\pm1$ agree modulo $r$, and likewise for $\eta$.

\emph{Non-central semisimple elements.} Here the values of $\xi_1,\xi_2$ coincide, and so do those of $\eta_1,\eta_2$. They are given by the quadratic characters of $\F_Q^\times$ and of the norm-one group of $\F_{Q^2}^\times$. Restricted to $\F_q^\times$ and to the norm-one group of $\F_{q^2}^\times$, these are again the quadratic characters, because $r$ is odd.

\emph{Regular unipotent elements and their negatives.} The values at $\pm N$ and $\pm N'$ are of the form $\pm\omega$ or $\pm\omega^*$, over $\F_q$ and over $\F_Q$. By Euler's criterion,
\[\sqrt{\delta Q}=\bigl(\sqrt{\delta q}\bigr)^r=\sqrt{\delta q}\cdot(\delta q)^{(r-1)/2}\equiv\kappa\sqrt{\delta q}\pmod{\mathfrak r}.\]
Since $\delta q$ is prime to $r$, we have $\sqrt{\delta q}\not\equiv-\sqrt{\delta q}\pmod{\mathfrak r}$. So $\omega_Q\equiv\omega$ if $\kappa=1$, and $\omega_Q\equiv\omega^*$ if $\kappa=-1$, where $\omega_Q=\frac12(1+\sqrt{\delta Q})$.

So if $\kappa=1$, the values of $\xi^{(Q)}_i$ and $\xi_i$ agree modulo $\mathfrak r$ at all elements of $G$. If $\kappa=-1$, the values of $\xi^{(Q)}_1$ and $\xi_2$ agree, and so do those of $\xi^{(Q)}_2$ and $\xi_1$. The same holds for $\eta$. Lemma~\ref{lem:detect} gives the claims.
\end{proof}

\begin{prop}\label{prop:sl2-general}
For every odd prime $r\nmid|\SL_2(\F_q)|$,
\[\gl_r\bigl(\ch^{(Q)}_{A_\pm}\bigr)=\leg{\delta q}r\,\ch^{(q)}_{A_\pm}\qquad\text{(Legendre symbol).}\]
\end{prop}

\begin{proof}
This follows from \eqref{eq:sl2}, over $\F_q$ and over $\F_Q$, and Lemma~\ref{lem:sl2-corr}.
\end{proof}

\begin{rem}\label{rem:sl2}
(1) If $r\equiv1\pmod e$, then $r\equiv1\pmod{4p}$, so $\leg{-1}r=1$ and, by quadratic reciprocity, $\leg pr=\leg rp=1$. Hence $\leg{\delta q}r=1$, in accordance with Proposition~\ref{prop:sl2}. The sign $\leg{\delta q}r$ comes from a single fact: by Euler's criterion, $(\sqrt{\delta q})^{r-1}=(\delta q)^{(r-1)/2}\equiv\leg{\delta q}r\pmod r$. This can also be expressed in Galois-theoretic terms. For an integer $m$ prime to $r$, let $\mathrm{Frob}_r$ be the automorphism of $\Q(\mu_m)$ with $\zeta\mapsto\zeta^r$ for all $\zeta\in\mu_m$. It is characterized by $\mathrm{Frob}_r(x)\equiv x^r\pmod{\mathfrak r}$ for all algebraic integers $x\in\Q(\mu_m)$ and all primes $\mathfrak r$ above $r$. Now $\sqrt{\delta q}\in\Q(\mu_p)$, and $\mathrm{Frob}_r(\sqrt{\delta q})=\pm\sqrt{\delta q}$. Comparing with Euler's criterion modulo $\mathfrak r$ gives $\mathrm{Frob}_r(\sqrt{\delta q})=\leg{\delta q}r\sqrt{\delta q}$. If $r\equiv1\pmod e$, then $\mathrm{Frob}_r$ is the identity on $\Q(\mu_e)$, which contains $\sqrt{\delta q}$ and all character values of $G$. This is the role of the congruence condition in Conjecture~\ref{conj:BC}.

(2) The constant depends on the normalization, in accordance with Remark~\ref{rem:conj}(1). If $\varphi$ is replaced by $c\varphi$ with $c$ a root of unity, the constant is multiplied by $c^{r-1}$. For example, with the normalization $\ch^{(q)}_{A_\pm}(\pm N)=q^{1/2}$, which differs from \eqref{eq:sl2} by a fourth root of unity $c$ with $c^2=\delta$, the constant becomes $\leg{\delta}r\leg{\delta q}r=\leg qr$.

(3) The constant can be $-1$. For example, for $q=3$ and $r=5$ we have $\delta=-1$ and $\leg{-3}5=-1$.
\end{rem}

\begin{abs} {\bf The cuspidal character sheaf of $\Sp_4$.}\label{ss:sp4}
Let $\G=\Sp_4$. By Lusztig's classification \cite{L84,L85}, $\G$ has a unique cuspidal character sheaf $B$. It is unipotent, and it is supported on the closure of $\mathrm{cl}(s)\cdot(C\times C)$, where $s=\operatorname{diag}(1,-1,-1,1)$, $Z_\G(s)\cong\SL_2\times\SL_2$, and $C$ is the regular unipotent class of $\SL_2$.

Let $\theta_0=1_G,\theta_9,\dots,\theta_{12},\theta_{13}=\mathrm{St}$ be the unipotent characters of $G$, in the notation of \cite{Sr68}; see also \cite[Table~2.8]{GeMa}. By \cite[Example~2.7.27]{GeMa}, the class function
\[\Gamma_1:=\tfrac12\bigl(\theta_9+\theta_{10}-\theta_{11}-\theta_{12}\bigr)\]
is the characteristic function of $B$, for a suitable choice of $\varphi$. Its support consists of the elements $su$, where $s$ is conjugate to $\operatorname{diag}(1,-1,-1,1)$ and $u$ is regular unipotent in $C_\G(s)$, and its non-zero values are $\pm q$ \cite[\S A.2]{Sr91}. This is consistent with the decompositions of the Deligne--Lusztig characters $R^G_{T}(1)$ in \cite[\S A.1]{Sr91}: they show that $\theta_9+\theta_{10}-\theta_{11}-\theta_{12}$ spans the orthogonal complement of the uniform functions in the span of $\theta_9,\dots,\theta_{12}$.

We normalize $\varphi$ so that $\ch^{(q)}_B=\Gamma_1^{(q)}$, and use the induced isomorphism over $\F_Q$. Since $\dim\G=10$ and $\dim\operatorname{supp}B=8$, the values $\pm q$ show that $\varphi$ is normalized in the sense of Definition~\ref{defn:normalized}. Fix $g_1\in G$ with $\Gamma^{(q)}_1(g_1)\neq0$. The stalk of $B$ at $g_1$ is one-dimensional, so \eqref{eq:eigen} gives $\ch^{(Q)}_B(g_1)=\Gamma^{(q)}_1(g_1)^r$, as $r$ is odd. The functions $\ch^{(Q)}_B$ and $\Gamma^{(Q)}_1$ are characteristic functions of $B$ over $\F_Q$ for two isomorphisms $(F^r)^*B\to B$, so they differ by a scalar factor. Comparing their values $\pm Q$ at $g_1$, we see that this factor is $\pm1$. Thus
\begin{equation}\label{eq:B}
\ch^{(q)}_B=\Gamma^{(q)}_1,\qquad \ch^{(Q)}_B=c\,\Gamma^{(Q)}_1\quad\text{for some }c\in\{\pm1\}.
\end{equation}
\end{abs}

\begin{prop}\label{prop:sp4-conj}
Conjecture~\ref{conj:BC} holds for $B$: we have $\gl_r(\ch^{(Q)}_B)=\ch^{(q)}_B$ for every prime $r\equiv1\pmod e$.
\end{prop}

\begin{proof}
By \eqref{eq:B}, $\ch^{(q)}_B$ and $\ch^{(Q)}_B$ are linear combinations of unipotent characters with coefficients $\pm\frac12$, and $\varphi$ is normalized. Since $r>4$, Corollary~\ref{cor:explicit} applies with $M=2$.
\end{proof}

Again the character table gives more precise information, for all odd primes $r\nmid|G|$.

\begin{prop}\label{prop:sp4}
Let $r$ be an odd prime not dividing $|\Sp_4(\F_q)|$. Then $\gl_r(\theta^{(Q)})=\theta^{(q)}$ for every unipotent character $\theta$, with the labels of \cite{Sr68}. Moreover, $c=1$ in \eqref{eq:B}, and $\gl_r(\ch^{(Q)}_B)=\ch^{(q)}_B$.
\end{prop}

\begin{proof}
The unipotent characters of $\Sp_4(\F_q)$ are rational-valued \cite{Sr68}, and those of $\Sp_4(\F_Q)$ are $F$-stable, as one checks directly using Srinivasan's table. By Srinivasan's table, the value of $\theta$ at an element $g$ is given by a polynomial in $q$ with coefficients in $\Z[\tfrac12]$. This polynomial depends only on the type of the conjugacy class of $g$, that is, on the centralizer of the semisimple part of $g$ and on the class of the unipotent part in it. An element $g\in\Sp_4(\F_q)$ has the same type in $\Sp_4(\F_Q)$. Indeed, the types of $F$-stable maximal tori change by $w\mapsto w^r$, and $w^r$ is conjugate to $w$ in the Weyl group, which has order~$8$, since $r$ is odd. Likewise, the parametrization of rational classes by component groups, which are elementary abelian $2$-groups here, is unchanged. So $\theta^{(Q)}(g)=P(Q)\equiv P(q)=\theta^{(q)}(g)\pmod r$, since $Q=q^r\equiv q\pmod r$. Lemma~\ref{lem:detect} gives the first claim.

By \eqref{eq:B} and the first claim, $\gl_r(\ch^{(Q)}_B)=c\,\gl_r(\Gamma^{(Q)}_1)=c\,\Gamma^{(q)}_1=c\,\ch^{(q)}_B$. To see that $c=1$, apply Lemma~\ref{lem:restriction} to the virtual character $h=2\ch^{(Q)}_B$. It gives $h(g_1)\equiv\gl_r(h)(g_1)\pmod r$, that is, $2\Gamma_1^{(q)}(g_1)^r\equiv2c\,\Gamma_1^{(q)}(g_1)\pmod r$. Now $\Gamma_1^{(q)}(g_1)=\pm q$ is prime to $r$, and $(\pm q)^r\equiv\pm q\pmod r$. Hence $c\equiv1\pmod r$, so $c=1$.
\end{proof}

\begin{rem}
(1) The proof does not use Cotner's theorem. Its arithmetic content is the congruence $q^r\equiv q\pmod r$, applied to the generic character table. This is exactly the mechanism of the Hartley--Turull congruence in type $A$ \cite[Prop.~7.5]{HT94}.

(2) Unlike Proposition~\ref{prop:sl2-general}, no sign appears here, for any odd $r\nmid|G|$. The reason is that $\ch_B$ takes rational values, so the Galois twist of Remark~\ref{rem:sl2}(1) acts trivially.

(3) For the non-cuspidal character sheaves of $\Sp_4$, Theorem~\ref{thm:reduction} reduces the conjecture to Lusztig's comparison theorem \eqref{eq:main}. The only case of \eqref{eq:main} for $\Sp_4$ not covered by \cite{L90,Sh96} is twisted induction from the Levi subgroup $\GL_1\times\Sp_2$ of its non-split form, for small $q$. We treat it in \cite{partII}.
\end{rem}

\begin{abs} {\bf The cuspidal unipotent character sheaves of $E_7$.}\label{ss:E7}
Let $\G$ be simple and simply connected of type $E_7$, with $F$ of split type, and assume that $p\neq2$. By \cite[\S6.2]{Ge25}, there are exactly two $F$-stable cuspidal unipotent character sheaves $A_1,A_2$ on $\G$. They have the same support $\overline{\Sigma}$, where $\Sigma$ is the $\G$-conjugacy class of an element $g_1=s_1u_1\in G$ with $s_1$ semisimple, $C_\G(s_1)$ of type $A_3\times A_3\times A_1$, and $u_1$ regular unipotent in $C_\G(s_1)$; here $\dim\G-\dim\Sigma=7$. We choose $g_1\in C\cup C'$ as in \cite[\S6.4]{Ge25}, where $C,C'$ are the two $G$-conjugacy classes in $\Sigma^F$ meeting $\mathbf B^F\dot w_c\mathbf B^F$; here $\mathbf B$ is an $F$-stable Borel subgroup and $\dot w_c$ is an $F$-fixed representative of a Coxeter element, as in \cite[\S4.6]{Ge25}. We normalize $\varphi_i\colon F^*A_i\to A_i$ so that $\varphi_i$ acts on the stalk at $g_1$ by $q^{7/2}=(q^{1/2})^7$. Here we assume, as in \cite[\S4.2]{Ge25}, that $q^{1/2}=\sqrt{p}^{\,f}$ for a fixed square root $\sqrt p$. This is the normalization of \cite[\S4.2]{Ge25}, and it is normalized in the sense of Definition~\ref{defn:normalized}. By \cite[Prop.~6.5]{Ge25},
\begin{equation}\label{eq:E7}
\begin{aligned}
\ch^{(q)}_{A_1,\varphi_1}&=\tfrac12\bigl([512_a']-[512_a]-E_7[\xi]+E_7[-\xi]\bigr),\\
\ch^{(q)}_{A_2,\varphi_2}&=\tfrac12\bigl([512_a']-[512_a]+E_7[\xi]-E_7[-\xi]\bigr),
\end{aligned}
\end{equation}
where $\xi=\mathrm{i}\,q^{1/2}$, and $[512_a],[512_a'],E_7[\pm\xi]$ are unipotent characters of $G$, in the notation of \cite[\S6.3]{Ge25}.
\end{abs}

\begin{prop}\label{prop:E7}
In the setting of \S\ref{ss:E7}, Conjecture~\ref{conj:BC} holds for $A_1$ and $A_2$: we have $\gl_r(\ch^{(q^r)}_{A_i,\varphi_i^{(r)}})=\ch^{(q)}_{A_i,\varphi_i}$ for $i=1,2$ and every prime $r\equiv1\pmod e$.
\end{prop}

\begin{proof}
The results of \cite{Ge25} hold for every power of $p$, in particular for $q^r$. Since the $G$-conjugacy class of $g_1$ meets $\mathbf B^F\dot w_c\mathbf B^F\subseteq\mathbf B^{F^r}\dot w_c\mathbf B^{F^r}$, the element $g_1$ also satisfies the condition of \cite[\S6.4]{Ge25} over $\F_{q^r}$. The induced isomorphism $\varphi_i^{(r)}$ acts on the stalk at $g_1$ by $(q^{7/2})^r=(q^r)^{7/2}$, which is the normalization of \cite[\S4.2]{Ge25} over $\F_{q^r}$. Hence \eqref{eq:E7} also holds over $\F_{q^r}$, with $\xi$ replaced by $\mathrm{i}\,(q^r)^{1/2}$. Since $r>4$, Corollary~\ref{cor:explicit} applies with $M=2$.
\end{proof}

As remarked in \cite[\S6.4]{Ge25}, the characters $[512_a]$ and $[512_a']$, and likewise $E_7[\xi]$ and $E_7[-\xi]$, take the same values outside $\Sigma^F$; they can only be distinguished by their values on $\Sigma^F$. Nevertheless, the conjecture determines their Glauberman correspondents.

\begin{prop}\label{prop:E7corr}
In the setting of \S\ref{ss:E7}, let $r\equiv1\pmod e$, and put $\xi_Q=\mathrm{i}\,Q^{1/2}$. Then $\gl_r$ maps
\[[512_a]^{(Q)},\quad[512_a']^{(Q)},\quad E_7[\xi_Q],\quad E_7[-\xi_Q]\qquad\text{to}\qquad[512_a],\quad[512_a'],\quad E_7[\xi],\quad E_7[-\xi],\]
respectively, all with Glauberman sign $+1$.
\end{prop}

\begin{proof}
Write $\rho_1,\rho_2,\rho_3,\rho_4$ for the four characters of $\G^{F^r}$ on the left, and $\chi_1,\chi_2,\chi_3,\chi_4$ for those of $G$ on the right. By \eqref{eq:E7}, over $\F_q$ and over $\F_Q$, we have $\rho_1-\rho_2=-(\ch^{(Q)}_{A_1}+\ch^{(Q)}_{A_2})$ and $\rho_3-\rho_4=\ch^{(Q)}_{A_2}-\ch^{(Q)}_{A_1}$, and similarly over $\F_q$. These functions are $F$-invariant. Since irreducible characters are linearly independent, it follows that $\rho_1,\dots,\rho_4$ are $F$-stable. By Proposition~\ref{prop:E7},
\[\gl_r(\rho_1-\rho_2)=\chi_1-\chi_2\qquad\text{and}\qquad\gl_r(\rho_3-\rho_4)=\chi_3-\chi_4.\]
Since $\gl_r(\rho_j)=\varepsilon_{\rho_j}\rho_j^*$, where $\rho_1^*,\rho_2^*$ are distinct irreducible characters, the first identity leaves two possibilities: either $\rho_1^*=\chi_1$, $\rho_2^*=\chi_2$ and $\varepsilon_{\rho_1}=\varepsilon_{\rho_2}=1$; or $\rho_1^*=\chi_2$, $\rho_2^*=\chi_1$ and $\varepsilon_{\rho_1}=\varepsilon_{\rho_2}=-1$. We exclude the second possibility. The functions $\ch_{A_i}$ vanish at $1$, since $1\notin\overline{\Sigma}$, so $\chi_1(1)=\chi_2(1)$ and $\rho_1(1)=\rho_2(1)$. Moreover, $\rho_1(1)=\mathbb D(Q)$ and $\chi_1(1)=\mathbb D(q)$ for the degree polynomial $\mathbb D$ of $[512_a]$, which has coefficients in $|W|^{-1}\Z$ \cite[2.3.25]{GeMa}, where $W$ is the Weyl group. The prime divisors of $|W|$ are $2,3,5,7$, and they divide $|G|$, so $r\nmid|W|$, and $\mathbb D(Q)\equiv\mathbb D(q)\pmod r$. In the second case, Lemma~\ref{lem:restriction} would give $\rho_1(1)\equiv-\chi_2(1)\pmod r$, hence $2\chi_1(1)\equiv0\pmod r$. This is impossible, since $\chi_1(1)$ divides $|G|$ and $r$ is odd. The same argument applies to $\rho_3,\rho_4$.
\end{proof}

\begin{rem}
The other cuspidal unipotent character sheaves of exceptional groups, treated in \cite{Ge25}, can be handled in the same way. In fact, we hope to be able to settle Conjecture~\ref{conj:BC} for all cuspidal character sheaves in \cite{partII}.
\end{rem}

\appendix
\section{Integrality of characteristic functions}\label{sec:appendix}

Throughout this appendix, $\G$ is a connected reductive group over $\F_q$, where $q=p^f$, with Frobenius map $F\colon\G\to\G$, and $\ell\neq p$ is a prime. Character sheaves on $\G$ are certain simple perverse sheaves with coefficients in $\Qlb$ \cite{L85}. For an $F$-stable character sheaf $A$ and an isomorphism $\varphi\colon F^*A\to A$, we have the characteristic function $\ch_{A,\varphi}$ on $\G^F$. Lusztig's normalized isomorphism \cite[V, 25.1]{L85} is denoted $\varphi_A$; it is unique up to a root of unity. See \S\ref{ss:charfun} and Definition~\ref{defn:normalized} for details; we also use the square root $q^{1/2}$ fixed there.

In the proof of \cite[V, Thm.~25.6]{L85} (p.~153), Lusztig writes: ``It is known on general grounds that $\ch_{A,\varphi_A}(g)$ is an algebraic integer.'' Here we give an argument for this statement, in fact for the stronger statement that the individual eigenvalues of Frobenius on the stalks are algebraic integers (Theorem~\ref{thm:integral}). This is used in Proposition~\ref{prop:integrality}; for cuspidal character sheaves, which is the case needed in Section~\ref{sec:tables}, it is elementary (Remark~\ref{rem:cuspidal}). The argument below is our attempt to work out the details of an outline indicated to us by G.~Lusztig. For an introduction to $\ell$-adic cohomology with compact support, see \cite[Chap.~V]{Sr79}. The main ingredient is the following integrality theorem of Deligne (the case $T=\varnothing$ of the first assertion of \cite[XXI, App., Thm.~5.2.2]{SGA7}).

\begin{thm}[Deligne]\label{thm:deligne}
Let $Z$ be a separated scheme of finite type over a finite field $k$ of characteristic $p$, and let $\mathcal G$ be a constructible $E$-sheaf on $Z$, where $E$ is a finite extension of $\mathbb Q_\ell$ as in \cite[XXI, 5.0]{SGA7}. Assume that, for every closed point $z$ of $Z$, the eigenvalues of the geometric Frobenius at $z$ on the stalk of $\mathcal G$ at a geometric point over $z$ are algebraic integers. Then, for every $i$, the eigenvalues of the geometric Frobenius on $H^i_c(Z\otimes\bar k,\mathcal G)$ are algebraic integers.
\end{thm}

\begin{abs}{\bf Setup.}\label{ss:setup}
Let $(\Lb,\Sigma,\cE)$ be as in \cite[II, (8.1.1)]{L85}, with $\cE$ irreducible, $F\Lb=\Lb$, $F\Sigma=\Sigma$, $F^*\cE\cong\cE$, and such that $A_0=\operatorname{IC}(\overline\Sigma,\cE)[\dim\Sigma]$ is a cuspidal character sheaf on $\Lb$. Thus $\Lb$ is a Levi subgroup of a parabolic subgroup $\Pb$ of $\G$ (not necessarily $F$-stable), with unipotent radical $U_{\Pb}$; $\Sigma=Z^\circ(\Lb)\cdot C$ for an $\Lb$-conjugacy class $C$; and $\cE$ is equivariant for the transitive action $(l,z)\colon x\mapsto z^{n_0}lxl^{-1}$ of the connected group $\Lb\times Z^\circ(\Lb)$ on $\Sigma$, for some $n_0\ge1$ invertible in $\F_q$ \cite[II, (7.1.1), (7.1.2)]{L85}; this action is compatible with $F$. Let $Y=Y_{(\Lb,\Sigma)}$ be as in \cite[I, 3.11]{L85}. As in \cite[4.2--4.5]{L84}, let
\[\hat X=\{(g,x)\in\G\times\G\mid x^{-1}gx\in\overline\Sigma\cdot U_{\Pb}\},\qquad X=\{(g,x\Pb)\mid x^{-1}gx\in\overline\Sigma\cdot U_{\Pb}\},\]
let $\varpi\colon\hat X\to X$ be the natural map (a principal $\Pb$-bundle) and $\psi\colon X\to\G$, $(g,x\Pb)\mapsto g$ (a proper map). Let $d=\dim Y=\dim X$ \cite[4.3(a)]{L84}, let $\bar K$ be the complex denoted $K$ in \cite[4.4]{L84}, shifted by $d$, and let $K=\psi_!\bar K$. Thus $\varpi^*\bar K$ is a shift of $\hat\pi^*\operatorname{IC}(\overline\Sigma,\cE)$, where $\hat\pi\colon\hat X\to\overline\Sigma$, $(g,x)\mapsto\pi_{\Pb}(x^{-1}gx)$, and $\pi_{\Pb}\colon\Pb\to\Lb$ is the projection. By \cite[4.5]{L84}, we have $K=\operatorname{IC}(\overline Y,\mathcal L)[d]$, where $\mathcal L$ is a semisimple local system on $Y$; in particular, $K$ is semisimple. For $y\in Y$, the fibre $\psi^{-1}(y)$ is finite \cite[3.2, 4.3(c)]{L84}.

By Lang's theorem, $\Sigma^F\neq\varnothing$; fix $x_0\in\Sigma^F$. Let $H$ be the stabilizer of $x_0$ in $\Lb\times Z^\circ(\Lb)$; then $\cE$ corresponds to an irreducible representation $\rho$ of $\bar H=H/H^\circ$ on $V=\cE_{x_0}$ \cite[\S0]{L84}. Let $\phi_{\cE}\colon F^*\cE\to\cE$ be an isomorphism and $f=(\phi_{\cE})_{x_0}$. Since the equivariant structure of $\cE$ is unique \cite[\S0]{L84}, $\phi_{\cE}$ is compatible with it; hence $f$ normalizes $\rho(\bar H)$, some power of $f$ commutes with $\rho(\bar H)$ (as $F$ induces an automorphism of finite order of $\bar H$) and is therefore a scalar by Schur's lemma, and after rescaling $\phi_{\cE}$ we may assume that $f$ has finite order, as in the proof of \cite[V, 25.6]{L85}. Then the subgroup $\Gamma$ of $GL(V)$ generated by $\rho(\bar H)$ and $f$ is finite. We denote by $\phi_{\cE}$ also the induced isomorphism $F^*A_0\to A_0$, and by $\phi_K\colon F^*K\to K$ the induced isomorphism \cite[II, (8.1.3)]{L85}.
\end{abs}

\begin{prop}\label{prop:Kintegral}
In the setup of \S\ref{ss:setup}, let $n\ge1$.
\begin{enumerate}[label=(\alph*)]
\item For $x\in\Sigma^{F^n}$, the eigenvalues of $\phi_{\cE}^{(n)}$ on $\cE_x$ are roots of unity.
\item For $g\in\G^{F^n}$ and all $i$, the eigenvalues of $(\phi_K^{(n)})_{i,g}$ on $\cH^i_gK$ are algebraic integers; if $g\in Y$, they are roots of unity.
\end{enumerate}
\end{prop}

\begin{proof}
(a) Write $x=a\cdot x_0$ with $a\in\Lb\times Z^\circ(\Lb)$ and put $h=a^{-1}F^n(a)\in H$. Via the isomorphism $\cE_{x_0}\to\cE_x$ given by $a$ and the equivariant structure, $(\phi_{\cE}^{(n)})_x$ corresponds to $f^n\rho(\bar h)^{-1}\in\Gamma$, which has finite order.

(b) If $\beta^k$ is an algebraic integer (resp.\ a root of unity) for some $k\ge1$, then so is $\beta$; and $(\phi_K^{(nk)})_{i,g}=((\phi_K^{(n)})_{i,g})^k$. So we may replace $n$ by a multiple $m$ such that $F^m\Pb=\Pb$. Then $\varpi$, $\hat\pi$ and $\psi$ commute with $F^m$, and, since inverse image under $\varpi$ is fully faithful on perverse sheaves \cite[4.2.5]{BBD}, $\phi_{\cE}^{(m)}$ induces an isomorphism $\phi_{\bar K}\colon(F^m)^*\bar K\to\bar K$; by \cite[II, (8.2.3), (8.2.4)]{L85}, applied to $F^m$ and $\phi_{\cE}^{(m)}$, the induced isomorphism of $\psi_!\bar K=K$ is the one defined by $\phi_{\cE}^{(m)}$ as in \cite[II, (8.1.3)]{L85}, which is $\phi_K^{(m)}$ by construction.

Since $A_0$ is clean \cite[V, 23.1]{L85}, \cite{L12}, $\operatorname{IC}(\overline\Sigma,\cE)$ is $\cE$ extended by zero. Hence $\bar K=j_!\mathcal F^\circ[d]$, where $j$ is the inclusion of the open subset $X^\circ=\{(g,x\Pb)\mid x^{-1}gx\in\Sigma\cdot U_{\Pb}\}$ and $\mathcal F^\circ$ is the local system on $X^\circ$ with $\varpi^*\mathcal F^\circ=\hat\pi^*\cE$. The variety $X^\circ$ is irreducible, since $\varpi^{-1}(X^\circ)\cong\G\times\Sigma\cdot U_{\Pb}$ via $(g,x)\mapsto(x,x^{-1}gx)$. As the fibres of $\varpi$ are connected, the geometric monodromy group of $\mathcal F^\circ$ is contained in $\rho(\bar H)$; and at the $F^m$-fixed point $(x_0,\Pb)$, with $F^m$-fixed lift $(x_0,1)$, the stalk of $\mathcal F^\circ$ is $V$, on which $\phi_{\bar K}$ acts as $f^m$. So the Weil group of the $\F_{q^m}$-form of $X^\circ$, which is generated by the geometric fundamental group and a Frobenius element at $(x_0,\Pb)$, acts on $V$ through the finite group $\Gamma$; since $\Gamma$ is finite, this action extends continuously to the fundamental group. Hence $(\mathcal F^\circ,\phi_{\bar K})$, a priori a Weil sheaf in the sense of \cite[1.1.10]{WeilII}, comes from a lisse $E$-sheaf on the $\F_{q^m}$-form of $X^\circ$, with $E$ as in \cite[XXI, 5.0]{SGA7}, and its Frobenius eigenvalues at all closed points are roots of unity.

Now let $g\in\G^{F^m}$. By proper base change, $\cH^i_gK\cong H^{i+d}_c(\psi^{-1}(g)\cap X^\circ,\mathcal F^\circ)$, compatibly with Frobenius, and Theorem~\ref{thm:deligne} shows that the eigenvalues are algebraic integers. If $g\in Y$, then $\psi^{-1}(g)$ is finite and contained in $X^\circ$ \cite[3.2, 4.3(c)]{L84}; so $\cH^i_gK$ is the direct sum of the stalks of $\bar K$ at the points of $\psi^{-1}(g)$, which are permuted by Frobenius, and a power of Frobenius stabilizes each of them and acts with eigenvalues that are roots of unity.
\end{proof}

\begin{thm}\label{thm:integral}
Let $A$ be an $F$-stable character sheaf on $\G$ and let $\varphi_A\colon F^*A\to A$ be normalized. Then, for all $n\ge1$, $g\in\G^{F^n}$ and $i$, the eigenvalues of $(\varphi_A^{(n)})_{i,g}$ on $\cH^i_gA$ are algebraic integers. In particular, the values of $\ch^{(q^n)}_{A,\varphi_A^{(n)}}$ are algebraic integers.
\end{thm}

\begin{proof}
By \cite[II, (7.1.12), 10.5]{L85}, we may choose data as in \S\ref{ss:setup} such that $A$ is isomorphic to a direct summand of $K$; then $\operatorname{supp}A=\overline Y$, $d=\dim Y$, and $\cH^{-d}_yA\neq0$ for $y\in Y$. Let $\delta=(\dim\Lb-\dim\Sigma)/2$; then $\delta=(\dim\G-d)/2$ \cite[II, (8.2.2)]{L85}. Since the piece of $A_0$ in $\Lb$ is $\Sigma$ itself \cite[3.3]{L84}, Proposition~\ref{prop:Kintegral}(a) shows that $\varphi_0=q^\delta\phi_{\cE}$ is a normalized isomorphism for $A_0$; let $\varphi=q^\delta\phi_K$ be the induced isomorphism of $K$. So, by Proposition~\ref{prop:Kintegral}(b), the eigenvalues of $(\varphi^{(n)})_{i,g}$ are algebraic integers, and they are $q^{n\delta}$ times roots of unity if $g\in Y^{F^n}$.

Let $V_A=\operatorname{Hom}(A,K)\neq0$ and $\sigma_A(v)=\varphi\circ F^*(v)\circ\varphi_A^{-1}$, as in \cite[II, 10.4]{L85}. Since $K$ is semisimple and $A$ is simple, the evaluation map $A\otimes V_A\to K$ is a split monomorphism, which intertwines $\varphi_A^{(n)}\otimes\sigma_A^n$ with $\varphi^{(n)}$. Hence, if $\alpha$ is an eigenvalue of $(\varphi_A^{(n)})_{i,g}$ and $\mu$ is an eigenvalue of $\sigma_A^n$, then $\alpha\mu$ is an eigenvalue of $(\varphi^{(n)})_{i,g}$. For $g=y\in Y^{F^n}$ (which exists for suitable $n$) and $i=-d$, where $\cH^{-d}_yA\neq0$, both $\alpha$ and $\alpha\mu$ are $q^{n\delta}$ times roots of unity, since $\varphi_A$ is normalized; so the eigenvalues of $\sigma_A$ are roots of unity. Consequently, for arbitrary $n$, $g$ and $i$, we have $\alpha=(\alpha\mu)\mu^{-1}$ with $\alpha\mu$ an algebraic integer and $\mu$ a root of unity.
\end{proof}

\end{document}